\documentclass[a4paper,10pt]{article}
\usepackage[english]{babel}
\usepackage[utf8]{inputenc}
\usepackage{amssymb}
\usepackage{amsmath}
\usepackage{amsthm}
\usepackage{a4wide} 
\usepackage{breqn}
\usepackage{bbold}
\usepackage{appendix}
\usepackage[utf8]{inputenc}
\usepackage[T1]{fontenc}
\usepackage[colorlinks=true]{hyperref}
\newcommand{\Tr}{\mathrm{Tr}}
\newtheorem{theorem}{Theorem}

\newtheorem{corollary}[theorem]{Corollary}
\newtheorem{lemma}[theorem]{Lemma}
\theoremstyle{Remark}
\newtheorem{remarque}[theorem]{Remark}

\newcommand{\R}{\mathbb R}

\newcommand{\E}{\mathbb E}
\newcommand{\id}{I_d}

\title{A Dimension-Free Bound for the Entropic Central Limit Theorem.}

\begin{document}
\author{Tom Maitre}
\maketitle 

\begin{abstract}
Let $\mu$ be an isotropic probability measure on $\mathbb R^d$ with finite
Poincaré constant $C_P(\mu)$, and denote by $\mu^n$ the law of $\frac1{\sqrt n} \sum_{i=1}^n X_i$ where $(X_i)$ are independent random vectors with law $\mu$. We prove
that
\[
H(\mu^n\mid\gamma)
\leq \frac{2C_P(\mu)}{n-1+2C_P(\mu)}\,H(\mu\mid\gamma),
\]
where $\gamma$ is the standard Gaussian measure. 
In the log-concave case, combining our result with the resolution of the Kannan–Lovász–Simonovits conjecture, we get
$$H(\mu^n\mid\gamma)\le \frac{C}{n}H(\mu\mid\gamma),$$ where $C$ is a universal constant.  we obtain the optimal
decay $1/n$ and dimension-free bound. The proof proceeds through a dimension-free estimate for
the relative Fisher information, obtained by refining a projection method originally due to Barron and Johnson.
\end{abstract}

\section{Introduction}
Let \((X_i)_i\) be a sequence of i.i.d. random vectors in \(\mathbb{R}^d\) with common law \(\mu\), which we assume to be isotropic. Write
\begin{equation}\label{Z}
Z=\frac{X_1+\cdots+X_n}{\sqrt n},\end{equation} and let \(
\mu^n
\) denote the law of $Z$.
Then, $Z$ has zero mean and identity covariance. We denote the standard Gaussian
measure by $\gamma$. For probability measures $\nu$ and $\eta$, the
relative entropy is
\[
H(\nu\mid\eta)
=\int_{\mathbb R^d}\log\!\left(\frac{d\nu}{d\eta}\right)\,d\nu
\]
when $\nu\ll\eta$, and is $+\infty$ otherwise. Barron \cite{Bar86}
proved that $H(\mu^n\mid\gamma)$ tends to zero as soon as
$H(\mu\mid\gamma)$ is finite. Our aim is to quantify this convergence.

The choice of identity covariance is only a matter of normalization. Indeed, if $\mu$ is centered with positive definite
covariance $\Sigma$, let $\widetilde\mu=(\Sigma^{-1/2})_{\#}\mu$ and
let $\gamma_\Sigma$ be the centered Gaussian measure with covariance
$\Sigma$. Linear normalization commutes with taking sums, and a change of variables gives
\[
H(\widetilde\mu^{\,n}\mid\gamma)=H(\mu^n\mid\gamma_\Sigma).
\]
Thus a bound for the isotropic law $\widetilde\mu$ compares the original
sum with the Gaussian measure having the same covariance as $\mu$.

We assume throughout that $\mu$ satisfies a Poincaré inequality: 
there exists a constant $C>0$ such that 
\[
\operatorname{Var}_\mu(g)
\leq C\int_{\mathbb R^d}|\nabla g|^2\,d\mu.
\]
for all smooth $g$ for which both sides are finite, and we let $C_P(\mu)$ be the smallest such $C$. Applying the Poincaré inequality to a coordinate projection gives $C_P(\mu)\ge 1$.

In dimension one, the entropy jump inequality of Ball, Barthe and
Naor \cite{Bal02} yields
\[
H(\mu^n\mid\gamma)
\leq \frac{2^\varepsilon}{n^\varepsilon}\,H(\mu\mid\gamma),
\qquad
\varepsilon
=-\log_2\!\left(1-\frac{1}{2+2C_P(\mu)}\right),
\] Ball and Nguyen \cite{Bal12} extended the entropy jump inequality
to arbitrary dimensions under the additional assumption that $\mu$
is log-concave. Recall that a probability density $\rho$ on $\mathbb R^d$ is
log-concave if $\{\rho(x)>0\}$ is convex and
the restriction of $\log\rho$ to this set is concave.

Still in dimension one, Johnson and Barron \cite[Theorem~1.3]{Joh04}
obtained the optimal order $1/n$ by projecting the score of the
normalized sum onto the space of additive functions. They first
proved a decay estimate for the relative Fisher information involving
the restricted Poincaré constant. Integrating along the
Ornstein--Uhlenbeck semigroup, they obtained, for every $n\geq1$,
\begin{equation}\label{johnson}
H(\mu^n\mid\gamma)
\leq \frac{2C_P(\mu)}{n-1+2C_P(\mu)}\,H(\mu\mid\gamma).
\end{equation}

For $h=d\mu/d\eta$, let us denote by $I(\mu\mid\eta)$ the relative Fisher information of $\mu$ with respect to $\eta$, if each quantity is well-defined, by
\[
 I(\nu\mid\eta)=4\int |\nabla\sqrt h|^2\,d\eta,
\]
or $I(\nu\mid\eta)=+\infty$ otherwise. For $d\ge 2$, Courtade, Fathi and Pananjady \cite{Cou19}
used Stein kernels to obtain an entropy bound under a Poincaré
inequality. For an isotropic measure $\mu$ with $C_P(\mu)\ge 1$, their estimate reads
\[
H(\mu^n\mid\gamma)
\leq \frac{d(C_P(\mu)-1)}{2n}
\log\!\left(1+\frac{n\,I(\mu\mid\gamma)}
{d(C_P(\mu)-1)}\right).
\]
For isotropic log-concave measures, Eldan, Mikulincer and Zhai
\cite{Eld20} used a martingale embedding to prove that
\[
H(\mu^n\mid\gamma)
\le C\frac{d^{11}}{n}.
\]
Recent progresses on KLS and on stochastic localization allows to improve this bound to
\[
H(\mu^n\mid\gamma)
= O\left(\frac dn\right),
\]
see \cite{Mai26}, but again, only in the log-concave case.

More recently, Deng, Wang and Xu \cite{Den26} extended
the projection method of Johnson and Barron to arbitrary dimension.
More precisely, they proved that, for every $n\geq1$,
\[
H(\mu^n\mid\gamma)
\leq \frac{2dC_P(\mu)}{n-1+2dC_P(\mu)}\,H(\mu\mid\gamma).
\]

Our main result is the following:

\begin{theorem}\label{thm_main}
Let $\mu$ be an isotropic probability measure on $\mathbb R^d$ satisfying
a Poincaré inequality with constant $C_P(\mu)$. For every $n\geq 1$,
\begin{equation}\label{th_fisher}
I(\mu^n\mid\gamma)
\leq \frac{2C_P(\mu)}{n-1+2C_P(\mu)}\,I(\mu\mid\gamma).
\end{equation}
Moreover, 
\begin{equation}\label{eq_zz}
H(\mu^n\mid\gamma)
\leq \frac{2C_P(\mu)}{n-1+2C_P(\mu)}\,H(\mu\mid\gamma).
\end{equation}
\end{theorem}

Thus \eqref{eq_zz} removes
the factor $d$ from the estimate of \cite{Den26} under the same
Poincaré assumption and recovers
\eqref{johnson} in arbitrary dimension. 
 Moreover, in the log-concave context, the KLS Theorem, proved by \cite{Biz26} and \cite{Son26}, asserts that there exists a universal constant $C>0$ such that \begin{equation}\label{KLS}C_P(\mu)\le C,\end{equation} for every log-concave and isotropic measure.
 Combining Theorem~\ref{thm_main} with \eqref{KLS} and the lower bound
$C_P(\mu)\geq 1$, we obtain the dimension-free bound
\[
H(\mu^n\mid\gamma)\leq \frac{C'}{n}H(\mu\mid\gamma),
\]
where $C'>0$ is universal, and the same bound holds for the relative Fisher information. This recovers the order $d/n$ when $H(\mu\mid\gamma)$ is of order $d$
and gives a proportionally smaller bound if
$H(\mu\mid\gamma)=o(d)$. The result also has optimal dependence on $n$, see \cite{Bob13}. 

We follow the projection approach of Johnson and Barron \cite{Joh04},
extended to arbitrary dimension by Deng, Wang and Xu \cite{Den26}.
Using a conditional Bessel inequality, we retain the full Fisher
information matrix in the norm throughout the projection estimate.
This refinement avoids a factor of $d$ in the resulting bound.

\section{Preliminaries}

Given a random vector $X$ with density $f$ and finite Fisher
information with respect to Lebesgue measure, we let $$\rho_X=\nabla\log f(X)$$ be its score. The following results are classical. We refer the reader to \cite{Joh04}
for details on the integration by parts formula and item $\textit 5$.

\begin{lemma}[Properties of the score]
\label{IPP}
Let $X$ be a random vector with finite second 
moments and finite Fisher information. Then 
we have the following:  
\begin{enumerate} 
\item For $\lambda\neq0$, $\rho_{\lambda X} = \lambda^{-1} \rho_X$;
\item $\E \rho_X = 0$;
\item $\E \rho_X \otimes X = -\id$; 
\item  For every smooth bounded function \(g:\R^d\to\R^d\) with
bounded first derivatives and every \(x\in\R^d\),
\[
\E[g(x+X)\otimes\rho_X]=-\E[Dg(x+X)],
\]
where \((Dg)_{ij}=\partial_j g_i\) the differential of $g$.
\item If $Y$ is a random vector independent of $X$, we have 
\[ \rho_{X+Y} =  \E [ \rho_X \mid X+Y  ] . \]
\end{enumerate} 
\end{lemma} 

We now use the preceding lemma to derive the properties of the Gaussian
score \[s_X=\rho_X+X,\] that we shall need below.
If \(X\) is isotropic, then items~2 and~3 of Lemma~\ref{IPP} give
\(\E[s_X]=0\) and
\begin{equation}\label{isotropy}
\E[s_X\otimes X]=0.
\end{equation}
By definition, the relative Fisher information is 
\begin{equation}\label{info_fisher} 
I (\mu \mid \gamma ) = \Vert s_X\Vert_2^2,
\end{equation}
where $\lVert Y\rVert_2=(\E\lvert Y\rvert^2)^{1/2}$
and $\lvert\cdot\rvert$ denotes 
the Euclidean norm for scalars, vectors, or matrices depending on the context.
For the projection estimates below, we assume that $\mu$ is isotropic and has finite Fisher
information. Fix $n\in\mathbb N^*$ and let $X_1,\dots,X_n$ be i.i.d. random vectors with
law $\mu$. Recall that $Z$, defined in \eqref{Z}, has law $\mu^n$.
By exchangeability, we have
\begin{equation}\label{etape}\E[X_i\mid Z]=Z/\sqrt n.\end{equation} By items 1 and 5 of Lemma~\ref{IPP},
$\E[\rho_{X_i}\mid Z]=\rho_Z/\sqrt n$. Hence
\begin{equation}\label{eq_cond_score}
\E[s_{X_i}\mid Z]=s_Z/\sqrt n.
\end{equation}
Also, by isotropy and  \eqref{isotropy},
\begin{equation}\label{eq_fisher_matrix}
\E[s_X\otimes s_X]=\E[\rho_X\otimes\rho_X]-\id.
\end{equation}

The subspace of $L^2 ( \Omega , \mathcal A, \mathbb{P} ; \R^d )$ 
of square-integrable random vectors of the form 
\[ 
g_1 ( X_1 ) + \dotsc + g_n (X_n) 
\] 
where $g_i : \R^d \to \R^d $ are measurable and 
satisfy $g_i(X_i)\in L^2$
is called the ridge space. 
Note that when $Y$ is a random vector having expectation $0$ 
the orthogonal projection of $Y$ onto the ridge space is 
\begin{equation}\label{projection_ortho}
\widehat Y := \sum_{i=1}^n \E [ Y \mid X_i ] . 
\end{equation}

\begin{lemma}\label{le-lemme}
For every $u\in\mathbb S^{d-1}$, we have
$$\Vert\langle s_Z,u\rangle\Vert_2^2
\leq
\Vert\langle\widehat s_Z,u\rangle\Vert_2
\Vert\langle s_X,u\rangle\Vert_2.$$
In particular,
$$I(\mu^n\mid\gamma)^2\leq I(\mu\mid\gamma)\cdot\Vert\widehat s_Z\Vert_2^2.$$
\end{lemma}
\begin{proof}
By \eqref{projection_ortho}, \(\widehat s_Z=\sum_{i=1}^n\E[s_Z\mid X_i]\).
Since the summands are independent, centered and identically
distributed, the cross terms vanish and
\begin{equation}\label{projection_score}
\E[\widehat s_Z\otimes\widehat s_Z]
=n\,\E\!\left[\E[s_Z\mid X_1]\otimes\E[s_Z\mid X_1]\right].
\end{equation}

Fix \(u\in\mathbb S^{d-1}\). By \eqref{eq_cond_score}, conditioning
first on \(Z\) and then on \(X_1\), we obtain
\begin{align*}
\lVert \langle s_Z,u\rangle\rVert_2^2
&=\sqrt n\,\E\big[\langle s_{X_1},u\rangle
                        \langle s_Z,u\rangle\big]\\
&=\sqrt n\,\E\big[\langle s_{X_1},u\rangle
                        \langle\E[s_Z\mid X_1],u\rangle\big].
\end{align*}
By Cauchy--Schwarz and \eqref{projection_score} evaluated in
direction \(u\),
\begin{align*}
\lVert \langle s_Z,u\rangle\rVert^4_2
&\leq n\,\lVert \langle s_{X_1},u\rangle\rVert_2^2\,
\lVert\langle\E[s_Z\mid X_1],u\rangle\rVert_2^2\\
&=\lVert\langle s_{X_1},u\rangle\rVert_2^2\,
   \lVert\langle\widehat s_Z,u\rangle\rVert_2^2.
\end{align*}
Taking square roots, summing over an orthonormal basis
\((e_j)_{j=1}^d\), and applying Cauchy--Schwarz once more gives
\[
I(\mu^n\mid\gamma)
\leq \sum_{j=1}^d
\|\langle\widehat s_Z,e_j\rangle\|_2\,
\|\langle s_{X_1},e_j\rangle\|_2
\leq \|\widehat s_Z\|_2\,I(\mu\mid\gamma)^{1/2}.\qedhere
\] 
\end{proof}

\begin{remarque} 
Since $Y \mapsto \widehat Y$ is an orthogonal projection, by \eqref{info_fisher},
we have 
\[
\Vert \widehat s_Z \Vert_2^2 \leq \Vert s_Z \Vert_2^2 = I(\mu^n \mid \gamma) .  
\]
So the lemma implies in particular that
$I ( \mu^n \mid \gamma ) \leq I ( \mu \mid\gamma)$, 
which can also be seen as a consequence 
of the classical Blachman--Stam inequality. 
\end{remarque}

We shall use the
following conditional form of Bessel's inequality.

\begin{lemma}\label{besselbis}
   Let $\mathcal G$ be a sub-$\sigma$-algebra and let $(V_1,\dots,V_d)$ be a finite sequence of     square integrables random variables satisfying $\E[V_i V_j\mid\mathcal G] = \delta_{ij}$, for all $i,j$. Then, for every square-integrable random variables $X$, we have
    \[
    \sum_{j=1}^d \left|\E[XV_j\mid\mathcal G]\right|^2
    \leq \E[X^2\mid\mathcal G],\qquad\qquad \text{almost surely}.
    \]
\end{lemma}
\begin{proof}
Expanding the square and using hypothesis, we see that
\[
\begin{aligned}
0
\leq \E\left[\left(X-\sum_{j=1}^d
\E[XV_j\mid\mathcal G]V_j\right)^2\middle|\mathcal G\right]
&=\E[X^2\mid\mathcal G]
-\sum_{j=1}^d\left|\E[XV_j\mid\mathcal G]\right|^2,
\end{aligned}
\]
which is the result.
\end{proof}

Applying the previous result to each coordinates of random vector, we obtain the following variant.
\begin{corollary}\label{Bessel}
   Let $\mathcal G$ be a sub-$\sigma$-algebra, let $W\in L^2(\Omega,\R^m)$ be a random vector. Assume that $\E[W\otimes W\mid \mathcal G]$ is deterministic and let $$C=\E[W\otimes W\mid\mathcal G].$$ Then, for every $U\in L^2(\Omega,\R^d)$,
    \[
    \E[\lvert U\rvert^2\mid\mathcal G]
    \geq \left\lvert\E[U\otimes W\mid\mathcal G]C^{-1/2}\right\rvert^2,\qquad\quad\text{almost surely}.
    \] 
\end{corollary}
\begin{proof}
Since $\E[U\otimes W\mid\mathcal G]C^{-1/2} = \E[U\otimes (C^{-1/2}W)\mid\mathcal G],$ it is enough to treat the case where $C=I_m$.
Applying Lemma~\ref{besselbis} to the family
$(W_j)_{1\leq j\leq m}$ and to $U_i$ yields
\[
\E[U_i^2\mid\mathcal G]\geq
\sum_{j=1}^m|\E[U_iW_j\mid\mathcal G]|^2.
\]
Summing over $i=1,\dots,d$ gives the result.
\end{proof}

\section{Proof of the main result}

The core of the Barron--Johnson projection method is the next lemma.
Let $f:\R^d\to\R^d$ be such that $f(Z)$ is centered and square
integrable. We denote by $T$ the random vector $f(Z)$. Recall that, by \eqref{projection_ortho},
\[
\widehat{T}=\sum_{i=1}^n\E[T\mid X_i]
\]
is the projection of $T$ onto the ridge space. In dimension one, the following estimate was obtained by Johnson
and Barron \cite[Lemmas~3.3--3.4 and Eq.~(10)]{Joh04}. For gradient fields, the following lemma sharpens
the multidimensional estimate of Deng, Wang and Xu
\cite[Lemma~3.1]{Den26}. 

\begin{lemma}\label{lem2}
Assume that $\mu$ satisfies a Poincaré inequality with constant $C_P(\mu)$,
and that $f$ is the gradient of a smooth function. Then
\begin{equation}\label{eq_gradient_projection}
\|T-\widehat{T}\|_2^2
\geq \frac{n(n-1)}{2C_P(\mu)}
\Big\|\mathcal I^{-1/2}
\big(\E[T\mid X_1]+\E[T\otimes\rho_{X_1}]X_1\big)\Big\|_2^2,
\end{equation} where $\mathcal I = \E[\rho_X\otimes\rho_X]$ is the Fisher information matrix of $\mu$.
\end{lemma}

\begin{proof}
For $i=1,\dots,n$ we let
\begin{equation}\label{delta}
\Delta_i
=\E[T\mid X_1,\dots,X_i]
-\E[T\mid X_1,\dots,X_{i-1}]
-\E[T\mid X_i].
\end{equation}
The $\Delta_i$ are the increments of the martingale obtained by
conditioning $T-\widehat T$ successively on $X_1,\ldots,X_i$.
By orthogonality of the martingale increments in $L^2$, we have
\begin{equation}\label{decompo-ortho}
\|T-\widehat{T}\|_2^2
=\sum_{i=2}^n\|\Delta_i\|_2^2.
\end{equation}
Next, by independence and by item $\textit{2}$ of Lemma \ref{IPP}, \begin{align*}
\E\left[\left(\sum_{k=1}^{i-1}\rho_{X_k}\right)\otimes \left(\sum_{k=1}^{i-1}\rho_{X_k}\right)\right]
=(i-1)\mathcal I.
\end{align*}
Applying Corollary~\ref{Bessel} with $U=\Delta_i$,
$W=\sum_{k=1}^{i-1}\rho_{X_k}$ and $C=(i-1)\mathcal I$ yields
\begin{equation}\label{bbbb}
\E[|\Delta_i|^2\mid X_i]
\geq \frac{1}{i-1}
\left\rvert
\E\left[\Delta_i\otimes\sum_{k=1}^{i-1}\rho_{X_k}
\,\middle|\,X_i\right]\mathcal I^{-1/2}
\right\lvert^2.
\end{equation}

To bound the right-hand side from below, fix $k<i$ and recall the definition \eqref{delta} of $\Delta_i$. Since $\rho_{X_k}$ is $X_k$-measurable, independent of $X_i$, and centered, we have
\begin{align*}
\E[\Delta_i\otimes\rho_{X_k}\mid X_i]
&=\E[T\otimes\rho_{X_k}\mid X_i]
  -\E\big[\E[T\mid X_1,\ldots,X_{i-1}]\otimes\rho_{X_k}\big]
  -\E[T\mid X_i]\otimes\E[\rho_{X_k}\mid X_i]\\
&=\E[T\otimes\rho_{X_k}\mid X_i]-\E[T\otimes\rho_{X_k}],
\end{align*}

Conditionally on the other summands, $X_k$ has law $\mu$ by independence.
Applying integration by parts in $X_k$ to each component of $f$
(Lemma~\ref{IPP}, item~4) and then conditioning on $X_i$, we obtain
\[
\E[f(Z)\otimes\rho_{X_k}\mid X_i]=-\frac{1}{\sqrt n}\E[Df(Z)\mid X_i].
\]
Taking expectations gives \begin{equation}\label{outils}\E[f(Z)\otimes\rho_{X_k}]=-\frac{1}{\sqrt n}\E[Df(Z)].\end{equation}
Substituting these identities and summing over $k<i$ yields
\begin{equation}\label{premier}
\E\left[\Delta_i\otimes\sum_{k=1}^{i-1}\rho_{X_k}\,\middle|\,X_i\right]
=-\frac{i-1}{\sqrt n}\bigl(\E[Df(Z)\mid X_i]-\E[Df(Z)]\bigr).
\end{equation}
The previous matrix is therefore symmetric since $f$ is a
gradient and hence $Df$ is symmetric.  Using the property
$\lvert AB\rvert=\lvert BA\rvert$ for any symmetric matrices
$A$ and $B$ and taking expectations, we have
\begin{align}
\left\lVert
\E\left[\Delta_i\otimes\sum_{k=1}^{i-1}\rho_{X_k}
\,\middle|\,X_i\right]\mathcal I^{-1/2}
\right\rVert_2^2
&=\left\lVert
\mathcal I^{-1/2}\E\left[\Delta_i\otimes\sum_{k=1}^{i-1}\rho_{X_k}
\,\middle|\,X_i\right]
\right\rVert_2^2\nonumber\\
&=\frac{(i-1)^2}{n}
\left\lVert \mathcal I^{-1/2}\E[Df(Z)\mid X_i]
-\mathcal I^{-1/2}\E[Df(Z)]\right\rVert_2^2\nonumber\\
&\label{jsp}=\frac{(i-1)^2}{n}
\left\lVert \mathcal I^{-1/2}\E[Df(Z)\mid X_1]
-\mathcal I^{-1/2}\E[Df(Z)]\right\rVert_2^2,
\end{align}
where we have used \eqref{premier} and exchangeability
in the second and third equalities, respectively.
Now, we apply the Poincaré inequality to the coordinates of the function $F$ defined by
\[
F(x)=\mathcal I^{-1/2}
\bigg(\E\bigg[f\bigg(\frac{x+X_2+\dots+X_n}{\sqrt n}\bigg)\bigg]
-\frac{1}{\sqrt n}\E[Df(Z)]x\bigg).
\]
Since $\E[T]=0$ and $\E[X_1]=0$, we have $\E[F(X_1)]=0$.
Note that
\(
F(X_1)=\mathcal I^{-1/2}
(\E[T\mid X_1]-\frac{1}{\sqrt n}\E[Df(Z)]X_1)
\)
and that
\(
DF(X_1)=\frac{1}{\sqrt n}\mathcal I^{-1/2}
(\E[Df(Z)\mid X_1]-\E[Df(Z)]).
\)
Thus,
\begin{equation}\label{poincare}
\begin{aligned}
&\left\lVert
\mathcal I^{-1/2}\left(\E[T\mid X_1]
-\frac{1}{\sqrt n}\E[Df(Z)]X_1\right)
\right\rVert_2^2\\
&\qquad\leq \frac{C_P(\mu)}{n}
\left\lVert
\mathcal I^{-1/2}\left(\E[Df(Z)\mid X_1]-\E[Df(Z)]\right)
\right\rVert_2^2.
\end{aligned}
\end{equation}
Combining \eqref{jsp} and \eqref{poincare}, we obtain
\begin{equation}\label{cccc}
\left\lVert
\E\left[\Delta_i\otimes\sum_{k=1}^{i-1}\rho_{X_k}
\,\middle|\,X_i\right]\mathcal I^{-1/2}
\right\rVert_2^2
\geq \frac{(i-1)^2}{C_P(\mu)}
\left\lVert
\mathcal I^{-1/2}
\big(\E[T\mid X_1]-\frac{1}{\sqrt n}\E[Df(Z)]X_1\big)
\right\rVert_2^2.
\end{equation}
Using \eqref{outils} and \eqref{cccc} and combining the resulting
inequality with \eqref{bbbb} after taking expectations in the
latter yields
$$
\|\Delta_i\|_2^2
\geq \frac{i-1}{C_P(\mu)}
\Big\|\mathcal I^{-1/2}
\big(\E[T\mid X_1]+\E[T\otimes\rho_{X_1}]X_1\big)\Big\|_2^2.$$

Plugging this into \eqref{decompo-ortho}  yields the result.
\end{proof}

We are now in a position to prove Theorem~\ref{thm_main}. We first prove the bound in Fisher information. Integrating over $[0,\infty)$ yields the result in entropy by the De Bruijn formula : \begin{equation}\label{debruijn}
H(\mu\mid\gamma)=\int_0^\infty I(\mu P_t\mid\gamma)\,dt,
\end{equation} where $(P_t)_{t\ge 0}$ denotes the Ornstein-Uhlenbeck semigroup. See \cite{Car91} for details on the de Bruijn identity.

\begin{proof}[Proof of Theorem~\ref{thm_main}]
Apply Lemma~\ref{lem2} to the gradient of
\[
x\mapsto \log f(x)+\frac{|x|^2}{2},
\]
where $f$ is the density of $Z$. Then $T=s_Z$ and, since $\E[\rho_{X_1}\mid Z]=\rho_Z/\sqrt n$,
\begin{align*}
\E[s_Z\otimes\rho_{X_1}]
=\frac1{\sqrt n}\E[s_Z\otimes\rho_Z]
=\frac1{\sqrt n}\big(\E[s_Z\otimes s_Z]-\E[s_Z\otimes Z]\big)=\frac1{\sqrt n}\E[s_Z\otimes s_Z],
\end{align*}
where the last equality follows from \eqref{isotropy}. Then, by \eqref{eq_gradient_projection}, \begin{align*}\lVert s_Z-\widehat s_Z\rVert_2^2 &\ge \frac{n-1}{2C_P(\mu)}\left\lVert \mathcal I^{-1/2}(\sqrt n \E[s_Z\mid X_1]+\E[s_Z\otimes s_Z]X_1)\right\rVert_2^2 \nonumber\\ &= \frac{n-1}{2C_P(\mu)}\left[\left\lVert \mathcal I^{-1/2}(\sqrt n \E[s_Z\mid X_1])\right\rVert_2^2+\left\lVert \mathcal I^{-1/2}\E[s_Z\otimes s_Z]X_1\right\rVert_2^2\right],\end{align*}

 where we have used the fact that the cross term vanishes. Indeed,  by \eqref{etape} and
\eqref{isotropy},
\[
\E\left[\E[s_Z\mid X_1]\otimes X_1\right]
=\E[s_Z\otimes X_1]
=\E\left[s_Z\otimes \E[X_1\mid Z]\right]=\frac{1}{\sqrt n}\E[s_Z\otimes Z]=0.
\] Combining with \eqref{projection_score} and using isotropy, we finally obtain \begin{equation}\label{resultat1}\lVert s_Z-\widehat{s_Z}\rVert_2^2 \ge \frac{n-1}{2C_P(\mu)}\left[\left\lVert\mathcal I^{-1/2}\widehat{s_Z}\right\rVert_2^2 + \Tr\left(\mathcal I^{-1}\E[s_Z\otimes s_Z]^2\right)\right].\end{equation}

We write $$\mathcal I
=\sum_{i=1}^d\lambda_i e_i\otimes e_i,$$ where $\lambda_1,\dots,\lambda_d$ are the eigenvalues and $e_1,\dots,e_d$ the eigenvectors of $\mathcal I$.
From \eqref{eq_fisher_matrix},
\begin{equation}\label{valeurpropre}
\E[s_X\otimes s_X] = \mathcal I - \id.
\end{equation}
In particular, $\mathcal I \ge \id$. This is commonly known as the
Cramér--Rao inequality in the statistics literature.
Thus, \eqref{resultat1} becomes
\begin{equation}\label{e_iiiiiii}
\lVert s_Z-\widehat s_Z\rVert_2^2
\geq \frac{n-1}{2C_P(\mu)}
\sum_{i=1}^d\frac{1}{\lambda_i}
\left[
\E\langle\widehat s_Z,e_i\rangle^2
+\left|\E[s_Z\otimes s_Z]e_i\right|^2
\right].
\end{equation}

We bound $\langle \E[s_Z\otimes s_Z]e_i,e_i\rangle^2$ in two ways.
First, applying Lemma \ref{le-lemme} with $u=e_i$ and using
\eqref{valeurpropre}, we obtain
\[
\left\langle \E[s_Z\otimes s_Z]e_i,e_i\right\rangle^2
\leq (\lambda_i-1)\E\langle\widehat s_Z,e_i\rangle^2.
\]
Second, since $|e_i|=1$, the Cauchy--Schwarz inequality gives
\[
\left\langle \E[s_Z\otimes s_Z]e_i,e_i\right\rangle^2
\leq \left|\E[s_Z\otimes s_Z]e_i\right|^2.
\]
Taking a linear combination of these inequalities with coefficients
$1$ and $\lambda_i-1\geq 0$, respectively, yields
\[
\lambda_i\left\langle \E[s_Z\otimes s_Z]e_i,e_i\right\rangle^2
\leq (\lambda_i-1)
\left(
\E\langle\widehat s_Z,e_i\rangle^2
+\left|\E[s_Z\otimes s_Z]e_i\right|^2
\right).
\]
Applying the Cauchy–Schwarz inequality, we obtain
\begin{align*}
I(\mu^n\mid\gamma)
=\sum_{i=1}^d\left\langle\E[s_Z\otimes s_Z]e_i,e_i\right\rangle
&\leq \sum_{i=1}^d\sqrt{\lambda_i-1}
\left(
\frac{
\E\langle\widehat s_Z,e_i\rangle^2
+\left|\E[s_Z\otimes s_Z]e_i\right|^2
}{\lambda_i}
\right)^{1/2}\\&\leq\left(\sum_{i=1}^d (\lambda_i - 1)\right)^{1/2}\left(
\sum_{i=1}^d\frac{1}{\lambda_i}
\left[
\E\langle\widehat s_Z,e_i\rangle^2
+\left|\E[s_Z\otimes s_Z]e_i\right|^2
\right]
\right)^{1/2}\\&=I(\mu\mid\gamma)^{1/2}\left(
\sum_{i=1}^d\frac{1}{\lambda_i}
\left[
\E\langle\widehat s_Z,e_i\rangle^2
+\left|\E[s_Z\otimes s_Z]e_i\right|^2
\right]
\right)^{1/2}.
\end{align*}

Combining this with \eqref{e_iiiiiii} yields
\[
I(\mu\mid\gamma)\,\lVert s_Z-\widehat s_Z\rVert_2^2
\geq \frac{n-1}{2C_P(\mu)}\,I(\mu^n\mid\gamma)^2.
\]
Combining the previous inequality with Lemma \ref{le-lemme} again, and
using orthogonality, we obtain
\begin{align*}
\left(1+\frac{n-1}{2C_P(\mu)}\right)I(\mu^n\mid\gamma)^2
&\leq I(\mu\mid\gamma)
\big(\|s_Z-\widehat s_Z\|_2^2+\|\widehat s_Z\|_2^2\big)\\
&=I(\mu\mid\gamma)I(\mu^n\mid\gamma).
\end{align*}
Thus,
\[
I(\mu^n\mid\gamma)
\leq \frac{2C_P(\mu)}{n-1+2C_P(\mu)}\,I(\mu\mid\gamma),
\]

which is \eqref{th_fisher}. We now deduce the entropy bound. Recall that $(P_t)_{t\geq 0}$ denotes the
Ornstein--Uhlenbeck semigroup. If $X$ has law $\mu$ and $G$ is an
independent standard Gaussian vector, then $\mu P_t$ is the law of
\[
e^{-t}X+\sqrt{1-e^{-2t}}\,G.
\]
Applying this representation to each summand
with independent Gaussian vectors gives
\[
(\mu^n)P_t=(\mu P_t)^n.
\]

The measure $\mu P_t$ is isotropic. Moreover, by the scaling property and
subadditivity of the Poincaré constant,
\[
C_P(\mu P_t)
\leq e^{-2t}C_P(\mu)+(1-e^{-2t})C_P(\gamma)
\leq C_P(\mu),
\]
where we used $C_P(\gamma)=1$ and $C_P(\mu)\geq 1$.
For $t>0$, applying the Fisher information bound proved above to
$\mu P_t$, and using that $c\mapsto 2c/(n-1+2c)$ is nondecreasing gives
\begin{align*}
I((\mu^n)P_t\mid\gamma)
=I((\mu P_t)^n\mid\gamma)
&\leq \frac{2C_P(\mu P_t)}{n-1+2C_P(\mu P_t)}
      I(\mu P_t\mid\gamma)\\
&\leq \frac{2C_P(\mu)}{n-1+2C_P(\mu)}
      I(\mu P_t\mid\gamma).
\end{align*}
Integrating over $t\in(0,\infty)$ and applying the de Bruijn identity
\eqref{debruijn} to both $\mu^n$ and $\mu$, we obtain
\[
H(\mu^n\mid\gamma)
\leq \frac{2C_P(\mu)}{n-1+2C_P(\mu)}\,H(\mu\mid\gamma),
\]
which proves \eqref{eq_zz}.
\end{proof}


\begin{thebibliography}{99}

\bibitem[Art04]{Art04}
\textit{S. Artstein}, \textit{K. Ball},
\textit{F. Barthe} and \textit{A. Naor},
Solution of Shannon's problem on the monotonicity of entropy,
J. Amer. Math. Soc. 17, No. 4, 975--982 (2004).

\bibitem[Bal02]{Bal02}
\textit{K. Ball}, \textit{F. Barthe} and \textit{A. Naor},
Entropy jumps in the presence of a spectral gap,
Duke Math. J. 119, No. 1, 41--63 (2003).

\bibitem[Bal12]{Bal12}
\textit{K. Ball} and \textit{V. H. Nguyen},
Entropy jumps for isotropic log-concave random vectors and spectral gap,
Studia Math. 213, No. 1, 81--96 (2012).

\bibitem[Bar86]{Bar86}
\textit{A. R. Barron},
Entropy and the central limit theorem,
Ann. Probab. 14, No. 1, 336--342 (1986).

\bibitem[Biz26]{Biz26}
\textit{P. Bizeul},
Optimal $MM^*$ bounds for convex bodies,
arXiv:2607.29458 (2026).

\bibitem[Biz26b]{Biz26b}
\textit{P. Bizeul}, \textit{B. Klartag} and \textit{J. Lehec},
Presenting a proof of the Kannan--Lov\'asz--Simonovits conjecture,
arXiv:2610.05474 (2026).

\bibitem[Bob13]{Bob13} \textit{S. G. Bobkov}, \textit{G. P. Chistyakov} and \textit{F. Götze}, Rate of convergence and Edgeworth-type expansion in the entropic central limit theorem. Annals of Probability 41 (2013), 2479–2512.

\bibitem[Car91]{Car91}
\textit{E. A. Carlen} and \textit{A. Soffer},
Entropy production by block variable summation and central limit theorems,
Comm. Math. Phys. 140, No. 2, 339--371 (1991).

\bibitem[Che26]{Che26}
\textit{Y. Chen} and \textit{B. Klartag},
Digesting the proof of the sharp thin-shell inequality,
arXiv:2607.23307 (2026).

\bibitem[Cou19]{Cou19}
\textit{T. A. Courtade}, \textit{M. Fathi} and
\textit{A. Pananjady},
Existence of Stein kernels under a spectral gap, and discrepancy bounds,
Ann. Inst. Henri Poincar\'e Probab. Stat. 55,
No. 2, 777--790 (2019).

\bibitem[Den26]{Den26}
\textit{C.-S. Deng}, \textit{L. Wang} and \textit{L. Xu},
Quantitative bounds for high dimensional entropic CLT,
arXiv:2604.05861 (2026).

\bibitem[Eld20]{Eld20}
\textit{R. Eldan}, \textit{D. Mikulincer} and \textit{A. Zhai},
The CLT in high dimensions: quantitative bounds via martingale embedding,
Ann. Probab. 48, No. 5, 2494--2524 (2020).

\bibitem[Gua25]{Gua25}
\textit{Q. Guan},
On tail probability of the covariance matrix in Eldan's stochastic localization,
arXiv:2508.14943 (2025).

\bibitem[Joh04]{Joh04}
\textit{O. Johnson} and \textit{A. Barron},
Fisher information inequalities and the central limit theorem,
Probab. Theory Related Fields 129, No. 3, 391--409 (2004).

\bibitem[Kan95]{Kan95}
\textit{R. Kannan}, \textit{L. Lov\'asz} and
\textit{M. Simonovits},
Isoperimetric problems for convex bodies and a localization lemma,
Discrete Comput. Geom. 13, No. 3--4, 541--559 (1995).

\bibitem[Kla21]{Kla21}
\textit{B. Klartag} and \textit{E. Putterman},
Spectral monotonicity under Gaussian convolution,
Ann. Fac. Sci. Toulouse Math. (6) 32,
No. 5, 939--967 (2023).

\bibitem[Kla23]{Kla23}
\textit{B. Klartag},
Logarithmic bounds for isoperimetry and slices of convex sets,
Ars Inven. Anal., Paper No. 4, 17 pp. (2023).

\bibitem[Kla24]{Kla24}
\textit{B. Klartag} and \textit{J. Lehec},
Isoperimetric inequalities in high-dimensional convex sets,
Bull. Amer. Math. Soc. 62, No. 4, 575--642 (2025).

\bibitem[Kla24b]{Kla24b}
\textit{B. Klartag} and \textit{O. Ordentlich},
The strong data processing inequality under the heat flow,
IEEE Trans. Inform. Theory 71, No. 5, 3317--3333 (2025).

\bibitem[Kla24c]{Kla24c}
\textit{B. Klartag} and \textit{J. Lehec},
Affirmative resolution of Bourgain's slicing problem using Guan's bound,
Geom. Funct. Anal. 35, 1147--1168 (2025).

\bibitem[Kla25]{Kla25}
\textit{B. Klartag} and \textit{J. Lehec},
Thin-shell bounds via parallel coupling,
arXiv:2507.15495 (2025).

\bibitem[Leh13]{Leh13}
\textit{J. Lehec},
Representation formula for the entropy and functional inequalities,
Ann. Inst. Henri Poincar\'e Probab. Stat. 49,
No. 3, 885--899 (2013).

\bibitem[Lip01]{Lip01}
\textit{R. S. Liptser} and \textit{A. N. Shiryaev},
Statistics of random processes I: General theory,
2nd ed., Stochastic Modelling and Applied Probability,
Vol. 5, Springer, Berlin (2001).

\bibitem[Mai26]{Mai26} \textit{T. Maitre}, Improved Bounds for the Entropic Central Limit Theorem in the Log-Concave Case, arXiv:2610.31493 (2026).

\bibitem[Son26]{Son26}
\textit{Z. Song} and \textit{X. Zhang},
An $O(1)$ bound for the KLS constant,
arXiv:2610.01447 (2026).

\end{thebibliography}
\end{document}